\documentclass[11pt]{article}

\usepackage{fullpage}
\usepackage[dvipsnames]{xcolor}  % Coloured text etc.
\usepackage{tipa}
\usepackage{dsfont}
\usepackage{tikz-cd}
\usepackage{tikz, tikz-3dplot, pgfplots}
\usetikzlibrary{decorations.markings, patterns, decorations.pathmorphing}

\tikzset{->-/.style={decoration={
markings,
mark=at position #1 with {\arrow{>}}},postaction={decorate}}}

\usepackage[bbgreekl]{mathbbol}

\usepackage{amsmath,amsthm,verbatim,amssymb,amsfonts,amscd, graphicx,leftindex}
\usepackage{graphicx}
\usepackage{mathtools}
\usepackage{amsxtra}
\usepackage{amsmath}
\usepackage{amssymb}
\usepackage{amsfonts}
\usepackage{mathrsfs}
\usepackage{amsthm}
\usepackage[all]{xy}
\usepackage{enumitem}
\usepackage{hyperref}
\usepackage{subfigure}
\usepackage{mathabx}
\usepackage{euscript}
\usepackage{xargs}                      % Use more than one optional parameter in a new commands

\usepackage[colorinlistoftodos,prependcaption,textsize=tiny]{todonotes}
\newcommandx{\note}[2][1=]{\todo[linecolor=Plum,backgroundcolor=Plum!25,bordercolor=Plum,#1]{#2}}

\newtheoremstyle{example}{\topsep}{\topsep}%
     {}%         Body font
     {}%         Indent amount (empty = no indent, \parindent = para indent)
     {\bfseries}% Thm head font
     {.}%        Punctuation after thm head
     {2pt}%     Space after thm head (\newline = linebreak)
     {\thmname{#1}\thmnumber{ #2}\thmnote{ #3}}%         Thm head spec

\theoremstyle{example}
\newtheorem{exa}[equation]{Example}

\newtheorem{defi}[equation]{Definition}
\newtheorem{definition}[equation]{Definition}

\newtheorem{theorem}[equation]{Theorem}
\newtheorem{introthm}[equation]{Theorem}
\newtheorem{cor}[equation]{Corollary}
\newtheorem{corollary}[equation]{Corollary}

\newtheorem{lemma}[equation]{Lemma}
\newtheorem{prop}[equation]{Proposition}
\newtheorem{proposition}[equation]{Proposition}

\hypersetup{%
    colorlinks,%
    linkcolor={red!50!black},%
    citecolor={blue!50!black},%
    urlcolor={blue!80!black}%
}

\setlist[enumerate,1]{label=(\arabic{*})}
\setlist[enumerate,2]{label=(\roman{*})}
\setlist[enumerate,3]{label=(\alph{*})}

\def\A{ {\EuScript A}}

\def\B{ {\EuScript B}}

\def\Bop{ {\operatorname {B}}}

\def\C{{\EuScript C}}

\def\CC{\mathbb{C}}

\def\Cat{{\mathcal Cat}}
\def\Cat{{\EuScript Cat}}

\def\Ch{\operatorname{Ch}}

\def\cof{\operatorname{cof}}

\def\deltatwo{\mathbb{\Delta}}

\def\D{{\EuScript D}}

\def\epsl{{\epsilon^{\mathrm{L}}}}
\def\etar{{\eta^{\mathrm{R}}}}

\def\fib{\operatorname{fib}}

\def\Fun{\operatorname{Fun}}

\def\Hom{\operatorname{Hom}}

\def\id{\on{id}}

 \def\im{\on{im}}

\def\lr#1{\langle #1 \rangle}

\def\loc{\on{L}}

\def\Me{{\EuScript M}}

\def\M{{\operatorname{M}}}

\def\N{\operatorname{N}}
\def\NN{\mathbb{N}}

\def\on{\operatorname}

\def\op{{\operatorname{op}}}

\def\partwo{{\mathbb{\Lambda}}_{\infty}}

\def\phi{{\varphi}}

\def\Se{{\EuScript S}}

 \def\St{{\EuScript S}t}

\def\tfib{\operatorname{tfib}}
\def\tcof{\operatorname{tcof}}

\def\xitwo{\mathbb{\Xi}}

\def\ZZ{\mathbb{Z}}

 \def\={{\,\, \simeq\,\, }}
 \def\-{{\setminus}}
\def\<<{\langle {}\hskip -.1cm {}\langle}
\def\>>{\rangle \hskip -.1cm \rangle}

\usepackage[backend=biber,style=alphabetic,giveninits=true]{biblatex}
\makeindex
\author{Till Heine}
			
\title{A categorified paracyclic Dwyer-Kan correspondence}
\usepackage[bbgreekl]{mathbbol}
\begin{document}

\maketitle

\begin{abstract}
This paper establishes a categorification of the paracyclic Dwyer-Kan correspondence, yielding an equivalence between the $\infty$-category of $2$-paracyclic stable $\infty$-categories and the $\infty$-category of connective spherical complexes of stable $\infty$-categories. As an immediate consequence we obtain an $S^1$-action on the $\infty$-category of connective spherical complexes which significantly generalizes the action by twofold suspension $\Sigma^2$ on a stable $\infty$-category considered by Lurie. Specifically, this is the case of complexes concentrated in degree $1$. Taking homotopy fixed points of these actions also yields a categorified version of the cyclic Dwyer-Kan correspondence.
\end{abstract}

\setcounter{tocdepth}{2}
\tableofcontents

\numberwithin{equation}{section}

\section{Introduction}

In the theory of perverse sheaves, complex spaces $\mathbb{C}^n$ with the standard stratification
\begin{equation}
\nonumber
\{0\} \subset \mathbb{C} \subset \mathbb{C}^2 \subset \dots \subset \mathbb{C}^n
\end{equation}
are natural building blocks. Perverse sheaves on these stratified spaces are known (cf. \cite{dyckerhoff2026sheavespolynomialspolynomialsheaves}) to correspond to truncated ducomplexes
\[
\nonumber
\begin{tikzcd}
B_0 \arrow[r, "\delta"', shift right] & B_1 \arrow[l, "d"'] \arrow[r, "\delta"', shift right] & B_2 \arrow[l, "d"'] \arrow[r, "\delta"', shift right] & \dots \arrow[l, "d"'] \arrow[r, "\delta"', shift right] & B_{n-1} \arrow[l, "d"'] \arrow[r, "\delta"', shift right] & B_n \arrow[l, "d"']
\end{tikzcd}
\]
with two differentials $d$ and $\delta$ such that $\id-d\delta$ and $\id -\delta d$ are invertible in each degree. By \cite{DK85}, the category of such ducomplexes of abelian groups is equivalent to the category of paracyclic abelian groups. Concatenating, this yields an interpretation of perverse sheaves on complex space as paracyclic objects, which is described in a more intrinsic way in \cite{dyckerhoff2026sheavespolynomialspolynomialsheaves}.

In this paper, we build on the author's previous work \cite{heine:dk} in the duplicial case and on the results of \cite{DKSS:spherical} in the truncated paracyclic case to prove a categorified version of the paracyclic Dwyer-Kan correspondence in \cite{DK85}, which will allow a similar identification for the categorified notion of perverse schobers (introduced in \cite{KapranovSchechtman2018}) on $\CC^n$.

For this, as already in the categorified simplicial equivalence of \cite{dyck:dk},
we must utilize the
$2$-categorical version $\partwo$ of the paracyclic category. Due to the additional datum contained in a $2$-paracyclic object,
the resulting correspondence will have a somewhat different character than the classical correspondence. Namely, the $2$-categorical structure encodes in each dimension an infinite chain of adjunctions

\begin{equation}\label{eq:paradj}
\dots \dashv d_{n-1} \circ T_n \dashv T_n^{-1} \circ s_{n-1} \dashv d_0 \dashv s_0 \dashv \dots \dashv d_n \dashv T_n \circ s_0 \dashv d_1 \circ T_n^{-1} \dashv T_n \circ s_1 \dashv \dots
\end{equation}

of morphisms in $\mathbb{\Lambda}^{(\mathrm{op},-)}_{\infty}$ where $T_n$ denotes the paracyclic shift in dimension $n$.
In particular, it follows that the differential $d$ of the normalized chains $\on{C}(\A_{\bullet})$ of a $2$-paracyclic object has an
adjoint $d \dashv \delta$ determined by the adjunction
\[
        d_n \dashv s_{n}:= T_n \circ s_0.
\]
Therefore, the second differential is not
additional structure as in the decategorified case, but instead corresponds to the property of the differential $d$ having a right adjoint.

Restricting to the duplicial index category $\xitwo$, the only part of \eqref{eq:paradj} that remains is
\begin{equation}
\nonumber
d_0 \dashv s_0 \dashv \dots \dashv d_n \dashv T_n \circ s_0
\end{equation}
where all but the rightmost term are already present in $\deltatwo$, leading to the following:
\begin{introthm}[\cite{heine:dk}]
        \label{thm:duplicial_cat}
        The categorified normalized duchain complex functor $\on{C}$ and the categorified Dwyer-Kan nerve $\N_{\mathbb{\Xi}}$ induce an equivalence of $\infty$-categories
\begin{equation}
\nonumber
\on{C}: \loc \St_{\mathbb{\Xi}} \leftrightarrow \loc \Ch^{\mathrm{R}}_{\ge 0}(\St) : \N_{\mathbb{\Xi}}
\end{equation}
between the $\infty$-categorical localizations (at levelwise equivalences) of the following $1$-categories:
\begin{itemize}
        \item The category $\St_{\mathbb{\Xi}}$ of $\Cat_{\infty}$-enriched functors $\mathbb{\Xi}^{(\op,-)} \to \St$,
        \item the category $\Ch_{\ge 0}^{\mathrm{R}}(\St)$ of connective chain complexes of stable $\infty$-categories
                $\mathbb{N}^{\op} \to \St$, such that the differential admits a right adjoint in each degree,
                with morphisms given by those chain maps which commute with the right adjoint.

\end{itemize}
\end{introthm}
For a $2$-paracyclic correspondence, we must then investigate what additional assumption on the adjunction $d \dashv \delta$
corresponds to the presence of the infinite chain \eqref{eq:paradj}.
The condition on duchain complexes in the paracyclic Dwyer-Kan correspondence that $\id - \delta \circ d$ and $\id -d \circ
\delta$ are invertible  suggests that in the categorified context we should ask that the (co)fibers $\fib(\eta)$ and $\cof(\epsilon)$ of the unit
and counit of the adjunction $d \dashv \delta$ are equivalences, i.e. that $d \dashv \delta$ is a spherical adjunction.
Indeed, for such an adjunction we obtain a similar infinite chain of adjunctions mirroring \eqref{eq:paradj} and it was shown
in \cite{DKSS:spherical} that spherical functors induce $2$-paracyclic objects.

This suggests the following correspondence, which is the main result of this paper.

\begin{introthm}
        The categorified normalized duchain complex functor $\on{C}$ and the categorified paracyclic Dwyer-Kan nerve $\N_{\mathbb{\Lambda}_{\infty}}$
\begin{equation}
\nonumber
\on{C}:\loc \St_{\mathbb{\Lambda}_{\infty}} \leftrightarrow \loc \Ch^{\mathrm{S}}_{\ge 0}(\St): \N_{\mathbb{\Lambda}_{\infty}}
\end{equation}
induce an equivalence between the $\infty$-categorical localizations (at levelwise equivalences) of the following $1$-categories:
\begin{itemize}
        \item The category $\St_{\mathbb{\Lambda}_{\infty}}$ of $\Cat_{\infty}$-enriched functors $\partwo^{(\op,-)} \to \St$,
        \item the category $\Ch^{\mathrm{S}}_{\ge 0}(\St)$ of connective spherical chain complexes, i.e. of connective chain complexes of stable $\infty$-categories
                $\mathbb{N}^{\op} \to \St$, such that the differential is spherical in each degree,
                with morphisms given by those chain maps which commute with the right adjoint.

\end{itemize} 
\end{introthm}
Connective spherical complexes may be identified with perverse schobers  on the space $\CC^{\infty}$ (cf. \cite[\S 5]{christ2024complexesstableinftycategories}), so this result implies that all such
schobers may be identified with $2$-paracyclic objects.

As a consequence of the categorified Dwyer-Kan correspondence we obtain the following:
\begin{introthm}
        There is an $S^1$-action on the $\infty$-category of connective spherical complexes which is given, for a spherical complex $\B_{\bullet}$ and in degree $n$, by the composite
        \begin{equation}
\cof(\epsilon^{\mathrm{R}}_{n})^{n+1} \circ \fib(\eta^{\mathrm{R}}_n)^n \circ \Sigma^{(n+1)n}
\end{equation}
where $\epsilon^{\mathrm{R}}_{n}$ is the counit of the adjunction $d:\B_{n+1} \leftrightarrow \B_{n}:\delta$, the functor $\eta^{\mathrm{R}}_n$
is the unit of the adjunction $d: \B_n \leftrightarrow \B_{n-1}: \delta$ and $\Sigma$ is the suspension autoequivalence.

\end{introthm}
In particular, this action simplifies to the twofold suspension $\Sigma^2$ on complexes concentrated in degree $1$, which yields the action on stable $\infty$-categories from \cite{lurie:rotation}.

This paper is divided as follows. In \S \ref{section_prel}, we recall the $2$-categorical preliminaries and the main constructions appearing in the duplicial case. Further, we collect the necessary facts from the theory of spherical functors and semiorthogonal  decompositions.
In \S \ref{section_sphericaldiff}, we define the categorified normalized chains functor in the paracyclic case and
prove that the resulting chain complex is spherical. The complementary construction of the categorified paracyclic nerve
functor is introduced in \S \ref{section_par_nerve}. Various auxiliary constructions are employed to show that it is levelwise equivalent to the duplicial nerve. Finally, in \S \ref{sec:paratwo_equiv} we prove the main result and compute the $S^1$-action.

\subsection*{Funding}
The author acknowledges support from the Collaborative Research Center - SFB
1624 ``Higher structures, moduli spaces and integrability'' - 506632645.

\section{Preliminaries}\label{section_prel}
For conventions on the indexing categories, $(\infty,2)$-categories and Grothendieck constructions we refer the reader to the previous work \cite{heine:dk}. Here, we only give a brief summary of the primary ingredients in the duplicial case. We also review the relevant parts of the study of spherical functors and semiorthogonal decompositions from \cite{DKSS:spherical}.
\subsection{The duplicial equivalence}

We briefly review the main constructions involved in the proof of Theorem \ref{thm:duplicial_cat}.

We denote by $\Ch_{\ge 0}(\St) \subset \Fun(\NN^{\op},\St)$ the subcategory of $1$-categorical diagrams $(\B_{\bullet},d)$ such that
$d^2 \in \Fun(\B_{n+2},\B_n)$ is a zero object for all $n \ge 0$.
The normalized duchain complex functor $\on{C}:\St_{\mathbb{\Xi}} \to \Ch_{\ge 0}(\St)$ assigns to a $2$-duplicial stable $\infty$-category $\A_{\bullet}$ the chain complex, whose $n$-th term
$\on{C}(\A_{\bullet})_n=\bar{\A}_n \subset \A_n$ is the full subcategory spanned by the objects $a \in \A_n$ such that
\begin{equation}
\nonumber
d_i(a) \simeq 0 \text{ for } 0\le i \le n-1.
\end{equation}
The differential is given by the restriction of the final differential $d_n:\on{C}(\A_{\bullet})_n \to \on{C}(\A_{\bullet})_{n-1}$. The $2$-duplicial structure of $\A_{\bullet}$ ensures that this differential has a right adjoint, which can be explicitly described as follows:
There is, for $n \ge 0$, a cube $f_n:(\Delta^1)^n \to \mathbb{\Delta}([n],[n])$, given by:
\begin{equation}
\nonumber
f_n(a_0, \dots,a_{n-1}) : [n] \to [n], \, i \mapsto i+a_i
\end{equation}
with the convention that $a_n=0$.

Let $\pi_n:\A_n \to \A_n$ denote the total fiber $\tfib(\A_{\bullet} \circ f_n)$. This yields an adjunction
\begin{equation}
\nonumber
d_{n}:\bar{\A}_{n} \leftrightarrow \bar{\A}_{n-1}:\delta =\pi_n \circ s_n
\end{equation}
where $ s_n = T_n \circ s_0$ is the additional degeneracy introduced in $\xitwo$ with $d_{n} \dashv s_n$.

The duplicial Dwyer-Kan nerve assigns to a connective chain complex with right adjoints $\B_{\bullet} \in \Ch_{\ge 0}^{\mathrm{R}}(\St)$ the duplicial object which is given in degree $n$ by the full subcategory
\begin{equation}
\nonumber
\N_{\mathbb{\Xi}}(\B_{\bullet})_n \subset \Fun_{\mathbb{N}^{\mathrm{op}}}(\mathbb{N}^{\mathrm{op}}_{\langle n \rangle/},\chi(\B_{\bullet}))
\end{equation}
spanned by diagrams $A:\mathbb{N}^{\mathrm{op}}_{\langle n \rangle /} \to \chi(\B_{\bullet})$ such that:
\begin{enumerate}
\item For every $\sigma: \langle m \rangle \to \langle n \rangle$, which is not injective on $\{0, \dots, m\}$, $A(\sigma) \simeq 0$ in $\B_m$.
\item For $m \ge 1$ and $\alpha:\langle m \rangle \to \langle n \rangle$, which is injective on $\{0, \dots, m\}$, the cube
\begin{equation}\nonumber
\begin{tikzcd}
(\Delta^1)^{m+1} \arrow[r, "q_m"] & {\mathbb{N}^{\mathrm{op}}_{\langle m \rangle/}} \arrow[r, "\alpha \circ -"] & {\mathbb{N}^{\mathrm{op}}_{\langle n \rangle/}} \arrow[r, "A"] & \chi(\B_{\bullet})
\end{tikzcd}
\end{equation}
is $\pi$-coCartesian.

Here, $q_m:(\Delta^1)^{m+1} \to \mathbb{N}^{\mathrm{op}}_{\langle m \rangle /}$ is the cube with
\begin{equation}\label{eq:cube}
\begin{split}
q_m(a_0, \dots,a_{m-1},0)&=f_m(a_0, \dots,a_{m-1}) \\
q_m(a_0, \dots,a_{m-1},1)&=f_m(a_0, \dots,a_{m-1}) \circ \partial_{m}.
\end{split}
\end{equation}
\item For $m \ge 0$ and $\alpha: \langle m \rangle \to \langle n \rangle$, which is injective as a map $\mathbb{Z} \to \mathbb{Z}$, the morphism
        \[
                A(\widetilde{\alpha}) \to A(\alpha)
        \]
        induced by the strictly commutative triangle
\begin{equation}\nonumber
\begin{tikzcd}
{\langle m \rangle} \arrow[r, "\partial_{m+1}"] \arrow[rd, "\alpha"'] & {\langle m+1 \rangle} \arrow[d, "\widetilde{\alpha}"] \\
                                                         & {\langle n \rangle} 
\end{tikzcd}
\end{equation}
is $\pi$-Cartesian, where $\widetilde{\alpha}$ is defined by the commutativity of the above diagram and
\[
        \widetilde{\alpha}(m+1)=\alpha(0)+n+1.
\]
\end{enumerate}
\subsection{Semiorthogonal decompositions and spherical functors}
We review the relevant parts of the theory of spherical functors and semiorthogonal decompositions and refer the interested reader to \cite{DKSS:spherical} for a development in the setting of stable $\infty$-categories.
\begin{definition}A spherical functor is a functor $F:\A \to \B$ of stable $\infty$-categories admitting a right adjoint, such that the (co)fibers of the unit and counit of the adjunction are equivalences.
\end{definition}
As shown in \cite[Corollary 2.5.14]{DKSS:spherical}, a spherical functor admits left and right adjoints of all orders and each of
the adjunctions in the resulting chain of adjunctions satisfies the above invertibility condition. In this way, spherical functors
mirror the structure data \eqref{eq:paradj} inherent in a $2$-paracyclic $\infty$-category.

To analyze spherical functors, the following notion proves useful:
\begin{definition}
A semiorthogonal decomposition of a stable $\infty$-category $\C$ is a pair $(\A,\B)$ of full stable subcategories satisfying the following two conditions:
\begin{itemize}
\item The space of morphisms $\Hom_{\C}(b,a)$ is contractible for all $b \in \B$ and $a \in \A$.
\item Up to equivalence, every object $c \in \C$ is the fiber of a morphism $a \rightarrow b$ in $\C$ with $a \in \A$ and $b \in \B$.
\end{itemize} 
\end{definition}
Let $\{\A,\B\} \subset \Fun(\Delta^1,\C)$ denote the full subcategory spanned by morphisms $a \to b$ with $a \in \A$ and $b \in \B$. Then, if $(\A,\B)$ is a semiorthogonal decomposition of $\C$, the functor
\begin{equation}
\nonumber
\fib:\{\A,\B\} \to \C
\end{equation}
is an equivalence.

In the above setting, we further denote:
\begin{equation}
\nonumber
\begin{split}
\A^{\perp}&=\{c \in \C| \Hom_{\C}(a,c) \text{ is contractible for all } a \in \A \} \\
\leftindex^{\perp}{\A}&=\{c \in \C| \Hom_{\C}(c,a) \text{ is contractible for all } a \in \A\}
\end{split}
\end{equation}
If $\B$ is closed under equivalence, it follows that $\B = \leftindex^{\perp}{\A}$.

For a semiorthogonal decomposition $(\A,\B)$ of $\C$ there is an inner fibration $p:\chi(\A,\B) \to \Delta^1$ with
\begin{equation}\label{eq:chiAB_def}
        \chi(\A,\B) \subset \C \times \Delta^1
\end{equation}
consisting of those simplices $(\sigma: \Delta^n \to \C,j:\Delta^n \to \Delta^1)$ such that $\sigma | \Delta^{j^{-1}(0)} \subset \A$ and $\sigma | \Delta^{j^{-1}(1)} \subset \B$. We introduce special notation for specific classes of $\pi$-relative Kan extensions:
\begin{defi}
        Let $(\A,\B)$ be a semiorthogonal decomposition.
        \begin{enumerate}
                \item An edge $a \to b$ in $\C$ with $a \in A$, $b \in \B$ is called $(\A,\B)$-(co)Cartesian if it is $p$-(co)Cartesian when considered as an edge in $\chi(\A,\B)$.
                \item A cube $H:(\Delta^1)^n \times \Delta^1 \to \C$ is called $(\A,\B)$-(co)Cartesian
                        if $H(q,0) \in \A$ and $H(q,1) \in \B$ for all $q \in (\Delta^1)^n$ and $H$ is a $p$-relative (co)limit cube when considered as a diagram in $\chi(\A,\B)$.
        \end{enumerate}
\end{defi}

We now restrict to the specific semiorthogonal decomposition which will be treated in this paper. Given a spherical functor $F:\A \to \B$ of stable $\infty$-categories, we define
\begin{equation}
\nonumber
\C=\Fun_{\Delta^1}(\Delta^1,\chi(F)).
\end{equation}
Thus, an object of $\C$ is an arrow $a \to b$ in the Grothendieck construction of $F$. We identify $\A$ with the full subcategory of $\C$ spanned by the arrows of the form $a \to 0$ and $\B$ with the subcategory spanned by arrows of the form $0 \to b$. The tuple $(\A,\B)$ is then a semiorthogonal decomposition of $\C$.

Note that, for a spherical functor, the fibration $\pi:\chi(F) \to \Delta^1$ is biCartesian. We denote a right adjoint of $F$ by $G$ and illustrate the meaning of the above definition in this example. Note that $\A^{\perp}$ is given by the category of $\pi$-Cartesian morphisms
\[\begin{tikzcd}
	a & b,
	\arrow["{*}", from=1-1, to=1-2]
\end{tikzcd}\]
i.e. counit morphisms $G(b) \to b$.
\begin{enumerate}
        \item A morphism
\begin{equation}
\nonumber
\begin{tikzcd}
a \arrow[r] \arrow[d] & 0 \arrow[d] \\
0 \arrow[r]           & b
\end{tikzcd}
\end{equation}
is $(\A,\B)$-coCartesian if and only if it induces an equivalence $F(a)[1] \simeq b$.
\item A morphism 
\begin{equation}
\nonumber
\begin{tikzcd}
a \arrow[r] \arrow[d] & 0 \arrow[d] \\
0 \arrow[r]           & b
\end{tikzcd}
\end{equation}
is $(\A,\B)$-Cartesian if and only if it induces an equivalence $a \simeq G(b)[-1]$.
\item A morphism
\[
\begin{tikzcd}
G(b) \arrow[r] \arrow[d] & b \arrow[d] \\
a \arrow[r]           & 0
\end{tikzcd}
\]
is $(\A^{\perp},\A)$-coCartesian if and only if it induces an equivalence $G(b) \simeq a$.
\end{enumerate}
\begin{lemma}The following are equivalent for a biCartesian square
\begin{equation}
\nonumber
\begin{tikzcd}
a' \arrow[r] \arrow[d] & 0 \arrow[d] \\
a \arrow[r]            & b
\end{tikzcd}
\end{equation} in $\C$:
\begin{enumerate}
\item We have $a \in \A$, $b \in \B$ and $a' \in {\A}^{\perp}$.
\item The morphism $a \to b$ is $(\A,\B)$-Cartesian.
\item The morphism $a' \to a$ is $({\A}^{\perp},\A)$-coCartesian.
\end{enumerate}
\end{lemma}
\begin{proof}
This follows from the general theory or from the above description by straightforward calculation.
\end{proof}
Let $\Me$ denote the $\infty$-category of squares considered in the above lemma. The restriction morphisms
\begin{equation}
\nonumber
{\A}^{\perp} \leftarrow \Me \rightarrow \B
\end{equation}
are both trivial Kan fibrations. By choosing sections, we recover the natural equivalence ${\A}^{\perp} \simeq \B$, up to homotopy. These equivalences are known as mutation.

By the same method we construct inverse equivalences between $\{{\A}^{\perp},\A\}$ and $\{\A,\B\}$. Let $\D$ denote the $\infty$-category of diagrams
\begin{equation}
\nonumber
\begin{tikzcd}
                      & a' \arrow[d, "!"] \arrow[r] & 0 \arrow[d] \\
x \arrow[r] \arrow[d] & a \arrow[r, "*"] \arrow[d]  & b           \\
0 \arrow[r]           & y                           &
\end{tikzcd}
\end{equation}
in $\C$ such that $x,y,a \in \A$, $b \in \B$ and $a' \in {\A}^{\perp}$ and both squares are biCartesian. Restricting such a diagram to the arrow $x \to b$ yields a trivial Kan fibration
\begin{equation}
\nonumber
\D \to \{\A,\B\},
\end{equation}
and restricting to the morphism $a' \to y$ yields a trivial Kan fibration
\begin{equation}
\nonumber
\mathcal{D} \to \{{\A}^{\perp},\A\}.
\end{equation}
The following Lemma characterizes spherical functors in the context of semiorthogonal decompositions:
\begin{lemma}\label{cartesian_cocartesian_mutation}
For a spherical functor, the inverse equivalences $\{{\A}^{\perp},\A\} \leftrightarrow \{\A,\B\}$ map $({\A}^{\perp},\A)$-coCartesian edges to $(\A,\B)$-Cartesian edges and vice versa.
\end{lemma}
\begin{proof}
This reduces to \cite[Lemma 2.5.15]{DKSS:spherical} by \cite[Proposition 2.5.12]{DKSS:spherical}.
\end{proof}
In particular the $(\A^{\perp},\A)$-Cartesian morphisms in $\C$ are of the form
\[
\begin{tikzcd}
G(F(a)) \arrow[r,"*"] \arrow[d] & F(a) \arrow[d] \\
\cof(a \to G(F(a))) \arrow[r]           & 0
\end{tikzcd}
\]
\begin{cor}For a spherical functor, a cube $\Delta^1 \times (\Delta^1)^n \to \C$ is $(\A,\B)$-coCartesian if and only if its mutation is $({\A}^{\perp},\A)$-Cartesian.
\end{cor}
\begin{proof}
Using the explicit description of mutation, this reduces to Lemma \ref{cartesian_cocartesian_mutation}.
\end{proof}

\section{The spherical differential on normalized chains}\label{section_sphericaldiff}
For any $2$-paracyclic stable $\infty$-category $\A_{\bullet} \in \St_{\mathbb{\Lambda}_{\infty}}$ the differential
$d_{n+1}:\mathrm{C}(\A_{\bullet})_{n+1} \to \mathrm{C}(\A_{\bullet})_{n}$ admits a right adjoint in each degree by our work in the duplicial case.
This, however, does not yet reflect the presence of the infinite chain of adjunctions \eqref{eq:paradj} present in the $2$-paracyclic case. Leveraging this additional structure gives the following:
\begin{proposition}\label{spheradjprop}  For a $2$-paracyclic object $\A_{\bullet} \in \St_{\mathbb{\Lambda}_{\infty}}$ the differential \begin{equation}\nonumber
d_{n+1}:\mathrm{C}(\mathcal{A_{\bullet}})_{n+1} \to \mathrm{C}(\mathcal{A_{\bullet}})_{n}
\end{equation}
is a spherical functor for each $n \ge 0$.
\end{proposition}
We shall prove this proposition by explicitly exhibiting inverses to the twist and cotwist of the adjunction $d_{n+1} \dashv \delta$. This occupies the following series of lemmas.
\begin{lemma}For a $2$-paracyclic object $\A_{\bullet} \in \St_{\mathbb{\Lambda}_{\infty}}$, the differential $d_{n+1}:\on{C}(\mathcal{A_{\bullet}})_{n+1} \to \on{C}(\mathcal{A_{\bullet}})_{n}$ admits a left adjoint $\gamma \dashv d_{n+1}$.
\end{lemma}
\begin{proof}
The first step is the construction of a left adjoint to $\iota_n:\bar{\A}_n \to \A_n$ for $n \ge 0$. We have a cube $g_n:(\Delta^1)^n \to \mathbb{\Lambda}_{\infty}(\langle n \rangle,\langle n \rangle)$, given as
\begin{equation}
\label{eq:gcube}
g_n(a_0, \dots,a_{n-1}):\langle n \rangle \to \langle n \rangle, \quad i \mapsto i-1+a_i
\end{equation}
with the convention that $a_n=1$. This cube gives rise to a diagram
\begin{equation}
\nonumber
\begin{tikzcd}
(\Delta^1)^n  \arrow[r, "g_n"] & {\mathbb{\Lambda}_{\infty}(\langle n\rangle,\langle n   \rangle )} \arrow[r, "\A_{\bullet}"] & {\Fun(\A_n,\A_n)}.
\end{tikzcd}
\end{equation}

We obtain a functor $p_n:\A_n \to \A_n$ as the total cofiber $\tcof(\A_{\bullet} \circ g_n)$ of the cube.

Considerations parallel to \cite[Lemma 5.3]{heine:dk} show that this functor takes values in $\bar{\A}_n$ and establish an adjunction $p_n \dashv \iota_n$. The unit of this adjunction is given by the edge
\[
        \id=g_n(1,\dots,1)^* \to \tcof(\A_{\bullet} \circ g_n).
\]
From the data of a $2$-paracyclic object, we further have the adjunction
\begin{equation}
\nonumber
s_n:\A_{n} \leftrightarrow \A_{n+1}:d_{n+1}.
\end{equation}
By composition, this gives an adjunction 
\begin{equation}\nonumber
\gamma:=p_{n+1} \circ s_n: \bar{\A}_n \leftrightarrow \bar{\A}_{n+1}:d_{n+1}
\end{equation}
as desired.
\end{proof}
\begin{exa}
        For $n=2$ the square $g_2$ is given by
\[\begin{tikzcd}
	{(-1,0,2)} & (0,0,2) \\
	{(-1,1,2)} & (0,1,2)
	\arrow[from=1-1, to=1-2]
	\arrow[from=1-1, to=2-1]
	\arrow[from=1-2, to=2-2]
	\arrow[from=2-1, to=2-2]
\end{tikzcd}\]
(where the tuples represent a morphism $\phi:\lr{2} \to \lr{2}$ by its values $(\phi(0),\phi(1),\phi(2)$). The adjoint $\gamma \dashv d_2$ is therefore given by the total cofiber of the square
\[\begin{tikzcd}
	{\A(-1,0,1)} & \A(0,0,1) \\
	{\A(-1,1,1)} & \A(0,1,1).
	\arrow[from=1-1, to=1-2]
	\arrow[from=1-1, to=2-1]
	\arrow[from=1-2, to=2-2]
	\arrow[from=2-1, to=2-2]
\end{tikzcd}\]
(where the tuples represent morphisms $\lr{2} \to \lr{1}$).

\end{exa}
In the above setting, we denote the unit and counit of the adjunction
\begin{equation}
\nonumber
d_{n+1}:\bar{\A}_{n+1} \leftrightarrow \bar{\A}_n:\delta
\end{equation}
by $\eta^{\mathrm{R}}$ and $\epsilon^{\mathrm{R}}$ and those of the adjunction
\begin{equation}
\nonumber
\gamma:\bar{\A}_n \leftrightarrow \bar{\A}_{n+1}:d_{n+1}
\end{equation}
by $\eta^{\mathrm{L}}$ and $\epsilon^{\mathrm{L}}$ respectively.
\begin{lemma}\label{lem:etalepsr} The functors $\fib(\eta^{\mathrm{L}})$ and $\cof(\epsilon^{\mathrm{R}})$ are inverse equivalences.
\end{lemma}
\begin{proof}
We begin by giving explicit descriptions of these functors. Recall that
\[
        \delta \simeq \tfib( f_{n+1}^* \circ s_{n+1})
\]
and that the counit $\epsilon^{\on{R}}:  d_{n+1} \circ \delta \to \id$ is given by the natural edge
\[
        \tfib(d_{n+1} \circ f_{n+1}^* \circ s_{n+1} ) \to d_{n+1} \circ f_{n+1}(0,\dots,0)^* \circ s_{n+1} = \id.
\]

It follows that the functor $\cof(\epsilon^{\mathrm{R}})$ may be computed as the initial vertex of a limit cube $(\Delta^1)^{n+1} \to \Fun(\bar{\A}_n,\A_n)$ which maps $(a_0, \dots, a_{n}) \neq (0, \dots,0)$ to the functor corresponding to the cell
\begin{equation}
\nonumber
u{(a_0, \dots,a_n)}= \sigma_{n+1} \circ f_{n+1}(a_0,\dots,a_n) \circ \partial_{n+1} :\langle n \rangle \to \langle n \rangle, \quad i \mapsto i+a_i \text{ for } 0 \le i \le n.
\end{equation}
Similarly, $\fib(\eta^{\mathrm{L}})$ is the final vertex of a colimit cube $(\Delta^1)^{n+1} \to \Fun(\bar{\A}_n,\A_n)$ which maps a vertex $(a_0, \dots, a_n) \neq (1, \dots,1)$ in the punctured cube to the functor corresponding to the cell
\begin{equation}
\nonumber
v{(a_0, \dots,a_n)}:\langle n \rangle \to \langle n \rangle, \quad i \mapsto i-1+a_i \text{ for } 0 \le i \le n.
\end{equation}
We only  show that $\fib(\eta^{\mathrm{L}}) \circ \cof(\epsilon^{\mathrm{R}}) \simeq \id$; the other computation is analogous.

Let $P \subset \mathbb{\Lambda}_{\infty}(\langle n \rangle, \langle n \rangle)$ denote the poset spanned by the morphisms of the form
\[
    u(b_0, \dots,b_n) \circ v(a_0,\dots,a_n)
\]
except for the morphism $i \mapsto i-1$.
We make the following observations:
\begin{enumerate}
    \item \label{item:tip} The functor
        \[
            W:(\Delta^1)^{n+1}\backslash \{(0,\dots,0)\} \to P, (a_0, \dots,a_n) \mapsto v(a_0, \dots,a_n)=u(0, \dots,0) \circ v(a_0, \dots,a_n)
        \]
        is coinitial. The comma categories are nonempty because
        \begin{equation}\label{eq:rotation}
                u(a_0, \dots,a_n) \circ v(0, \dots,0) = v(a_n, a_0, \dots,a_{n-1})
        \end{equation}
        and they are then clearly filtered.
        \item \label{item:rotated_cube}
        The functor
        \[
            (\Delta^1)^{n+1}\backslash \{(0,\dots,0)\} \to P, (a_0, \dots,a_n) \mapsto u(a_0, \dots,a_n) \circ v(0, \dots, 0)
        \]
        is  coinitial. This follows immediately from observation \ref{item:tip}, because by \eqref{eq:rotation} this is simply a
        permutation of that cube.
    \item \label{item:cubes} For each $(a_0, \dots,a_n) \in (\Delta^1)^{n+1}\backslash \{ (0, \dots,0), (1,\dots,1)\}$ the cube
        \[
            (\Delta^1)^{n+1} \to \Fun(\bar{\A}_n,\A_n), (b_0, \dots, b_n) \mapsto (u(b_0, \dots,b_n) \circ v(a_0, \dots,a_n))^*
        \]
        is biCartesian. Indeed, there exists $0 \le k \le n$ with $k \notin \im v(a_0, \dots,a_n)$, which implies that the edges along the $k$-th coordinate axis are equivalences.

        This observation implies that $v(a_0, \dots,a_n)^* \simeq v(a_0, \dots, a_n)^* \circ \cof(\epsilon^{\mathrm{R}})$ for
        these $(a_0,\dots,a_n)$.
\end{enumerate}
We now consider a limit diagram $D:P^{\triangleleft} \to \Fun(\bar{\A}_n,\A_n)$ extending the assignment $\varphi \mapsto \varphi^*$.
The cube $D \circ W^{\triangleleft}$ has final vertex $\id=(u(0,\dots,0) \circ v(1,\dots,1))^*$ and it is biCartesian by fact \ref{item:tip}.
By fact \ref{item:rotated_cube} and \ref{item:cubes}, the colimit of this cube computes $\fib(\eta^{\mathrm{L}}) \circ \cof(\epsilon^{\mathrm{R}})$.
\end{proof}
The following lemma completes the proof of Proposition \ref{spheradjprop}.
\begin{lemma}\label{lem:etarepsl}
                The functors $\fib(\eta^{\mathrm{R}})$ and $\cof(\epsilon^{\mathrm{L}})$ are inverse equivalences.
\end{lemma}
\begin{proof}
We again begin by giving descriptions of these functors.
The unit of $d_{n+1} \dashv \delta$ is given by the composite
\[\begin{tikzcd}
	\id & {\tfib(f_{n+1}^*)} & {\tfib(f_{n+1}^* \circ s_{n+1} \circ d_{n+1})}
	\arrow["\simeq", from=1-1, to=1-2]
	\arrow[from=1-2, to=1-3]
\end{tikzcd}\]
(where the first map is an equivalence on $\bar{\A}_{n+1}$ because only $f_{n+1}(0,\dots,0)^* =\id$ is nonzero there).
It follows that we may compute
\begin{equation}
        \label{eq:etar}
        \fib(\eta^{\mathrm{R}}) \simeq \fib(\id \to \tfib(f_{n+1}^* \circ s_{n+1} \circ d_{n+1})).
        \end{equation}

Similarly,
\begin{equation}
        \label{eq:epsl}
        \cof(\epsilon^{\mathrm{L}}) \simeq \cof(\tcof(g_{n+1}^* \circ s_n \circ d_{n+1}) \to \id)).
\end{equation}
We only show that $\fib(\eta^{\mathrm{R}}) \circ \cof(\epsilon^{\mathrm{L}}) \simeq \id$; the other computation is similar.

We denote
\begin{equation}
\nonumber
\begin{split}
\widetilde{f}_{n+1}(a_0, \dots,a_n)^*&=f_{n+1}(a_0, \dots,a_n)^* \circ s_{n+1} \circ d_{n+1}, \\
\widetilde{g}_{n+1}(a_0, \dots,a_n)^*&=g_{n+1}(a_0, \dots,a_n)^* \circ s_n \circ d_{n+1}.
\end{split}
\end{equation}

By exactness, we may compute
\[
        \fib(\eta^{\mathrm{R}}) \circ \cof(\epsilon^{\mathrm{L}}) \simeq \fib( \cof(\epsl) \to \delta \circ d_{n+1} \circ
        \cof(\epsl)),
\]
so we obtain $ \fib(\eta^{\mathrm{R}}) \circ \cof(\epsilon^{\mathrm{L}})$ by taking the horizontal fibers and vertical cofibers of
the commutative square
\begin{equation}
        \label{eq:etaepssquare}
                \begin{tikzcd}
	{\gamma \circ d} & {\delta \circ d \circ \gamma \circ d} \\
	\id & {\delta \circ d}
	\arrow["{\etar \circ \gamma \circ d}", from=1-1, to=1-2]
	\arrow["\epsl"', from=1-1, to=2-1]
	\arrow["{\delta \circ d \circ \epsl}", from=1-2, to=2-2]
	\arrow["\etar"', from=2-1, to=2-2]
\end{tikzcd}\end{equation}
(where $d=d_{n+1}$). Using \eqref{eq:etar} and \eqref{eq:epsl}, we see that the square \eqref{eq:etaepssquare} is obtained
from the  diagram
\[
        (\Delta^1)^{n+1} \times (\Delta^1)^{n+1} \times (\Delta^1)^2 \to \Fun(\bar{\A}_{n+1},\A_{n+1})
\]
given as
\begin{equation}\label{eq:fgsquare}
\begin{tikzcd}
	{f_{n+1}(b_0,\dots,b_n)^* \circ \widetilde{g}_{n+1}(a_0,\dots,a_n)^*} & {\widetilde{f}_{n+1}(b_0,\dots,b_n)^* \circ \widetilde{g}_{n+1}(a_0,\dots,a_n)^*} \\
	{f_{n+1}(b_0,\dots,b_n)^* \circ g_{n+1}(a_0,\dots,a_n)^*} & {\widetilde{f}_{n+1}(b_0,\dots,b_n)^* \circ g_{n+1}(a_0,\dots,a_n)^*}
	\arrow[from=1-1, to=1-2]
	\arrow[from=1-1, to=2-1]
	\arrow[from=1-2, to=2-2]
	\arrow[from=2-1, to=2-2]
\end{tikzcd}
\end{equation}
by taking a mix of total fibers and cofibers (specifically, fibers along the $b_i$-coordinates, cofibers along the
$a_i$-coordinates, and horizontal fibers and vertical cofibers as above.)

We make the following observations:
\begin{enumerate}
        \item \label{item:idonly} Recall that $g_{n+1}(a_0,\dots,a_n)^*$ vanishes on $\bar{\A}_{n+1}$ unless $a_0=\dots=a_n=1$, and
                $f_{n+1}(b_0,\dots,b_n)^*$ vanishes on $\bar{\A}_{n+1}$ unless $b_0=\dots=b_n=0$. Therefore, we have
                \[
                        f_{n+1}(b_0,\dots,b_n)^* \circ g_{n+1}(a_0,\dots,a_n)^* \simeq 0 \in \Fun(\bar{\A}_{n+1},\A_{n+1})
                \]
                unless $a_0=\dots=a_n=1$ and $b_0=\dots=b_n=0$, in which case
                \[
                        f_{n+1}(0,\dots,0)^* \circ g_{n+1}(1,\dots,1)^* = \id \in  \Fun(\bar{\A}_{n+1},\bar{\A}_{n+1}).
                \]
        \item Similarly, we have
                \[
                        \widetilde{f}_{n+1}(b_0,\dots,b_n)^* \circ g_{n+1}(a_0,\dots,a_n)^* \simeq 0 \in \Fun(\bar{\A}_{n+1},\A_{n+1})
                \]
                unless $a_0=\dots=a_n=1$.
        \item If $a_0=0$, the morphism
                \[
f_{n+1}(b_0, \dots,b_n)^* \circ \widetilde{g}_{n+1}(0,a_1, \dots,a_n)^* \to \widetilde{f}_{n+1}(b_0, \dots,b_n)^* \circ
\widetilde{g}_{n+1}(0,a_1, \dots,a_n)^*
\]
is an equivalence because $\widetilde{g}_{n+1}(0,a_1,\dots,a_n)(n+1) = n = \widetilde{g}_{n+1}(0,a_1,\dots,a_n)(n+2)$.

\item \label{item:vertical_mor} If $a_0=1$, the morphism
\begin{equation}\nonumber
\nonumber
\widetilde{f}_{n+1}(b_0, \dots,b_n)^* \circ \widetilde{g}_{n+1}(1,a_1, \dots,a_n)^* \to \widetilde{f}_{n+1}(b_0, \dots,b_n)^* \circ g_{n+1}(1,a_1 \dots,a_n)^*
\end{equation}
is an equivalence because $\widetilde{g}_{n+1}(1,a_1,\dots,a_n)$ and $g_{n+1}(1,a_1,\dots,a_n)$ differ only on $n+1$ (and its
periodic translates) and $n+1$ is not contained in the image of $\widetilde{f}_{n+1}(b_0, \dots,b_{n})$.
\end{enumerate}
By the first three observations, the horizontal morphisms in \eqref{eq:fgsquare} are equivalences if $a_0=0$. By
\ref{item:vertical_mor}, the right vertical arrow in \eqref{eq:fgsquare} is an equivalence if $a_0=1$. Because $\id$ is the only
nonzero term in the bottom left by \ref{item:idonly}, it suffices to show that the restriction
\begin{equation}
        \label{eq:restricted_cube}
        f_{n+1}(b_0,\dots,b_n)^* \circ \widetilde{g}_{n+1}(1,a_1,\dots,a_n)^*
\end{equation}
of the upper left corner to the face $a_0=1$ is a biCartesian cube
\[
        (\Delta^1)^{n+1} \times (\Delta^1)^{n} \to \Fun(\bar{\A}_{n+1},\A_{n+1}).
\]
The above will then imply that $\fib(\etar) \circ \cof(\epsl) \simeq \id$. The proof of this last point is by induction. We first
note that the face of the cube \eqref{eq:restricted_cube} with $a_1=0$ is biCartesian, because the morphisms along the $b_0$-coordinate are equivalences. It thus
suffices to show that the face $a_1=1$ of the above cube is also biCartesian. Here, we again note that the face $a_2=0$ of this
subcube is biCartesian because the morphisms along the $b_1$-coordinate are equivalences, and so on.
\end{proof}
Let $\Ch_{\ge 0 }^{\mathrm{S}}(\St) \subset \Ch_{\ge 0 }^{\mathrm{R}}(\St)$ denote the full subcategory of connective spherical chain complexes, i.e. connective chain complexes of stable $\infty$-categories such that the differential is a spherical functor in each degree.
\begin{definition}The normalized spherical complex functor
\begin{equation}
\nonumber
\on{C}:\St_{\mathbb{\Lambda}_{\infty}} \to \Ch^{\mathrm{S}}_{\ge 0}(\St)
\end{equation}
is the functor fitting into the commutative diagram
\begin{equation}
\nonumber
\begin{tikzcd}
\St_{\mathbb{\Lambda}_{\infty}} \arrow[d] \arrow[r, "\on{C}"] & \Ch^{\mathrm{S}}_{\ge 0}(\St) \arrow[d] \\
\St_{\mathbb{\Xi}} \arrow[r,"\on{C}"] & \Ch^{\mathrm{R}}_{\ge 0}(\St)
\end{tikzcd}
\end{equation}
\end{definition}

\section{The paracyclic nerve construction}\label{section_par_nerve}
We define the categorified paracyclic nerve in analogy to the duplicial nerve. In this section, $\mathbb{N}^{\mathrm{op}}_{\langle n \rangle /}$ denotes the comma category of all morphisms $\langle m \rangle \to \langle n \rangle$ in $\mathbb{\Lambda}_{\infty}$ as opposed to just those in $\mathbb{\Xi}$ as previously.
\begin{definition}
For a spherical complex $\B_{\bullet} \in \Ch^{\mathrm{S}}_{\ge 0}(\St)$ the categorified paracyclic nerve $\N_{\mathbb{\Lambda}_{\infty}}(\B_{\bullet})$ is given in degree $n$ by the full subcategory
\begin{equation}\nonumber
\N_{\mathbb{\Lambda}_{\infty}}(\mathcal{B_{\bullet}})_n \subset \Fun_{\mathbb{N}^{\mathrm{op}}}(\mathbb{N}^{\mathrm{op}}_{\langle n \rangle/},\chi(\B_{\bullet}))
\end{equation}
spanned by diagrams $A:\mathbb{N}^{\mathrm{op}}_{\langle n \rangle/} \to \chi(\B_{\bullet})$ satisfying the following conditions:
\begin{enumerate}
\item For every $\sigma: \langle m \rangle \to \langle n \rangle$, which is not injective on $\{0, \dots, m\}$, the object $A(\sigma)$ is a zero object in $\B_m$.
\item For $m \ge 1$ and every $\alpha: \langle m \rangle \to \langle n \rangle$, which is injective on $\{0, \dots, m\}$, the induced cube
\begin{equation}\nonumber
\begin{tikzcd}
(\Delta^1)^{m+1} \arrow[r, "q_m"] & {\mathbb{N}^{\mathrm{op}}_{\langle m \rangle/}} \arrow[r, "\alpha \circ -"] & {\mathbb{N}^{\mathrm{op}}_{\langle n \rangle/}} \arrow[r, "A"] & \chi(\B_{\bullet})
\end{tikzcd}
\end{equation}
is $\pi$-coCartesian.
\item For each $m \ge 0$ and every $\alpha: \langle m \rangle \to \langle n \rangle$, which is injective as a map $\mathbb{Z} \to \mathbb{Z}$, the morphism 
\[
        A(\widetilde{\alpha}) \to A(\alpha)
\]
induced by the strictly commutative triangle
\begin{equation}\nonumber
\begin{tikzcd}
{\langle m \rangle} \arrow[r, "\partial_{m+1}"] \arrow[rd, "\alpha"'] & {\langle m+1 \rangle} \arrow[d, "\widetilde{\alpha}"] \\
                                                         & {\langle n \rangle}                              
\end{tikzcd}
\end{equation}
is $\pi$-Cartesian, where $\widetilde{\alpha}$ is defined by the commutativity of the above diagram and
\[
        \widetilde{\alpha}(m+1)=\alpha(0)+n+1.
\]
\end{enumerate}
The $2$-functoriality of the categorified paracyclic nerve is induced by that of $\mathbb{\Lambda}_{\infty} \to \Cat_{/\mathbb{N}^{\mathrm{op}}}$. This construction extends to a functor
\begin{equation}
\nonumber
\N_{\mathbb{\Lambda}_{\infty}}:\Ch^{\mathrm{S}}_{\ge 0}(\St) \to \St_{\mathbb{\Lambda}_{\infty}}.
\end{equation}
\end{definition}
Our next goal is to prove that, for any spherical complex $\B_{\bullet}$, restriction induces a weak equivalence $\N_{\mathbb{\Lambda}_{\infty}}(\B_{\bullet}) \to \N_{\mathbb{\Xi}}(\B_{\bullet})$ of $2$-duplicial objects. However, the above construction does not indicate how to obtain a diagram in the paracyclic nerve via Kan extensions. To remedy this, we give an auxiliary construction which generalizes the paracyclic $S$-construction given in \cite{DKSS:spherical}.

For the remainder of this section, we fix a spherical complex $\B_{\bullet}$ and the coefficient category of sections
$\C:=\Fun_{\mathbb{N}^{\mathrm{op}}}(\mathbb{N}^{\mathrm{op}},\chi(\B_{\bullet}))$ in the Grothendieck construction. The
$\infty$-category $\C$ is stable by \cite[Proposition 5.1.2.2]{lurie:htt}. For each $m \in \mathbb{N}$ let $\C_m \subset \C$ be the strictly full subcategory given by all the diagrams which are concentrated in degree $m$. The evaluation $\C_m \to \B_m$ is an equivalence. The pair $(\C_{m+1},\C_m)$ is a semiorthogonal decomposition of the full subcategory $\lr{\C_{m+1},\C_m} \subset \C$ spanned by diagrams which are concentrated in degrees $m$ and $m+1$.

We define, for $n \in \mathbb{N}$ a poset category $R(n)$. The objects of $R(n)$ are the following:
\begin{enumerate}
\item An object $\varphi$ for every morphism $\varphi: \langle m \rangle \to \langle n \rangle$ in $\mathbb{\Lambda}_{\infty}$.
\item An object $(-\infty,\varphi)$ for every morphism $\varphi: \langle m \rangle \to \langle n \rangle$ in
        $\mathbb{\Lambda}_{\infty}$.
\item An object $-\infty_m$ for every $m \in \mathbb{N}$.
\end{enumerate}
The morphisms are as follows:
\begin{enumerate}
\item  $\varphi \to \psi$ if there is a morphism $\varphi \to \psi$ in $\mathbb{N}^{\mathrm{op}}_{\langle n \rangle /}$,
\item $(-\infty,\varphi) \to (-\infty,\psi)$ if there is a morphism $\phi \Rightarrow \psi$ in $\mathbb{\Lambda}_{\infty}$,
\item $(-\infty,\varphi) \to \psi$ if $\varphi \to  \psi \circ \partial_0$ is a morphism in $\mathbb{N}^{\mathrm{op}}_{\langle n
        \rangle /}$,
\item $(-\infty,\varphi) \to -\infty_m$ for $\varphi:\langle m \rangle \to \langle n \rangle$,
\item $- \infty_m \to \varphi$ for $\varphi:\langle \ell \rangle \to \langle n \rangle$, $\ell \le m$.
\end{enumerate}

These poset categories assemble to give a $\Cat$-enriched functor $R:\mathbb{\Lambda}_{\infty} \to \Cat$.
There is, for each $m \ge 0$, a cube
\begin{equation}
\nonumber
q_m:(\Delta^1)^{m+1} \to R(m)
\end{equation}
defined as in \eqref{eq:cube}.
%Recall from (\ref{gcube}) the cube $g_m:[1]^m \to \mathbb{\Lambda}_{\infty}(\langle m \rangle, \langle m \rangle)$.
We further define a cube $h_m:(\Delta^1)^m \to \mathbb{\Lambda}_{\infty}(\langle m \rangle,\langle m \rangle)$ by
\begin{equation}\nonumber
h_m(a_1, \dots, a_m): \langle m \rangle \to \langle m \rangle, \quad i \mapsto i-1+a_i
\end{equation}
with the convention that $a_0=1$ (distinct from the cube $g$ where the convention was $a_n=1$).
There is a second family of standard cubes
\begin{equation}
\nonumber
\widetilde{q}_{m}:(\Delta^1)^{m+1} \to R(m)
\end{equation}
given as follows:
\begin{equation}
\nonumber
\begin{split}
\widetilde{q}_m(a_1, \dots,a_m,1)&=h_m(a_1,\dots,a_m) \\
\widetilde{q}_m(a_1, \dots,a_m,0)&=(-\infty,h_m(a_1, \dots,a_m) \circ \partial_0)
\end{split}
\end{equation}
\begin{definition}\label{parnerve}The full paracyclic nerve of $\mathcal{B_{\bullet}}$ is given in degree $n$ by the full subcategory
\begin{equation}
\nonumber
\M_{\text{full}}(\B_{\bullet})_n \subset \Fun(R(n),\C)
\end{equation}
spanned by diagrams $A:R(n) \to \C$ such that:
\begin{enumerate}
\item For $\varphi: \langle m \rangle \to \langle n \rangle$ we have $A(\varphi) \in \C_m$.

\item For $\varphi: \langle m \rangle \to \langle n \rangle$ that is not injective on $\{0, \dots, m\}$ the object $A(\varphi)$ is a zero object in $\C$.
\item For $m \ge 1$ and $\varphi: \langle m \rangle \to \langle n \rangle$ that is injective on $\{0, \dots,m\}$ the induced cube
\begin{equation}
\nonumber
\begin{tikzcd}
(\Delta^1)^{m+1} \arrow[r,"q_m"] & R(m) \arrow[r,"\varphi \circ -"] & R(n) \arrow[r,"A"] & \C
\end{tikzcd}
\end{equation}
is a relative colimit cube with respect to $(\C_m,\C_{m-1})$.
\item For $m \ge 1$ and $\varphi: \langle m \rangle \to \langle n \rangle$ injective on $\{0,\dots,m\}$ with $\varphi(m)=\varphi(0)+n+1$ the morphism $\varphi \to \varphi \circ \partial_m$ is $(\C_m,\C_{m-1})$-Cartesian.
\item For $m \ge 0$ the object $A(-\infty_m)$ is a zero object.
\item For $\varphi: \langle m \rangle \to \langle n \rangle$ we have $A(- \infty,\varphi) \in (\C_{m+1})^{\perp} \subset \lr{\C_{m+1},\C_m}$.
\item For $\varphi: \langle m \rangle \to \langle n \rangle$ that is not injective on $\{-1, \dots, m-1\}$ the object $A(-\infty,\varphi)$ is a zero object.
\item For $m \ge 1$ and $\varphi:\langle m \rangle \to \langle n \rangle$ that is injective on $\{0, \dots,m\}$ the induced cube
\begin{equation}
\nonumber
\begin{tikzcd}
(\Delta^1)^{m+1} \arrow[r,"\widetilde{q}_m"] & R(m) \arrow[r,"\varphi \circ -"] & R(n) \arrow[r,"A"] & \C
\end{tikzcd}
\end{equation}
is $((\C_m)^{\perp},\C_m)$-Cartesian.
\item For $m \ge 1$ and $\varphi:\langle m \rangle \to \langle n \rangle$ that is injective on $\{0, \dots, m\}$ such that $\varphi(0)+n+1=\varphi(m)$, the edge $(-\infty,\varphi \circ \partial_0) \to \varphi$ is $((\C_m)^{\perp},\C_m)$-coCartesian.
\item For $m \ge 1$ and $\varphi:\langle m \rangle \to \langle n \rangle$ that is injective on $\{0, \dots, m-1\}$ such that $\varphi(0)+n+1=\varphi(m)$, the square
\begin{equation}
\nonumber
\begin{tikzcd}
        {A(- \infty,\varphi \circ \partial_0)} \arrow[d] \arrow[r] & A(-\infty_{m-1}) \arrow[d]      \\
A(\varphi) \arrow[r]                                       & A(\varphi \circ \partial_m)
\end{tikzcd}
\end{equation}
is biCartesian in $\C$.
\end{enumerate}
\end{definition}
From the functoriality of $R(-)$, we get a $2$-paracyclic structure on $\M_{\mathrm{full}}(\B_{\bullet})$. This construction extends to a functor $\M_{\mathrm{full}}:\Ch_{\ge 0 }^{\mathrm{S}}(\St) \to \St_{\mathbb{\Lambda}_{\infty}}$.
\begin{definition}
For $n \in \mathbb{N}$ let $R_{\mathbb{\Lambda}_{\infty}}(n) \subset R(n)$ denote the full subcategory spanned by all the objects $\varphi: \langle m \rangle \to \langle n \rangle$ in $\mathbb{\Lambda}_{\infty}$. Let further $R_{\mathbb{\Xi}}(n) \subset R_{\mathbb{\Lambda}_{\infty}}(n)$ denote the full subcategory of $R_{\mathbb{\Lambda}_{\infty}}(n)$ spanned by the morphisms lying in $\mathbb{\Xi}$. We denote by
\begin{equation}
\nonumber
\M_{\mathbb{\Xi}}(\B_{\bullet})_n \subset \Fun(R_{\mathbb{\Xi}}(n),\C)
\end{equation}
and
\begin{equation}
\nonumber
\M_{\mathbb{\Lambda}_{\infty}}(\B_{\bullet})_n \subset \Fun(R_{\mathbb{\Lambda}_{\infty}}(n),\C)
\end{equation}
the full subcategories of diagrams satisfying the first four conditions of Definition \ref{parnerve}.
\end{definition}
There is a diagram of restriction morphisms:
\begin{equation}
\nonumber
\begin{tikzcd}
\M_{\mathrm{full}}(\B_{\bullet})_n \arrow[r, "r"] & \M_{\mathbb{\Lambda}_{\infty}}(\B_{\bullet})_n \arrow[r,"s"] & \M_{\mathbb{\Xi}}(\B_{\bullet})_n
\end{tikzcd}
\end{equation}
In the two following lemmas, we will show that $r$ and $s \circ r$ are equivalences, implying that $s$ is also an equivalence.
\begin{lemma}\label{lem:mutation_computation}
        The restriction functor
\begin{equation}
\nonumber
r:\M_{\mathrm{full}}(\B_{\bullet})_n \to \M_{\mathbb{\Lambda}_{\infty}}(\B_{\bullet})_n
\end{equation}
is a trivial Kan fibration.
\end{lemma}
\begin{proof}
We introduce an intermediate category
\begin{equation}
\nonumber
R_{\mathbb{\Lambda}_{\infty}}(n) \subset P(n) \subset R(n).
\end{equation}
$P(n)$ is spanned by $R_{\mathbb{\Lambda}_{\infty}}(n)$ and the objects $-\infty_m$ for $m \in \mathbb{N}$. Let 
\begin{equation}
\nonumber
\A_n  \subset \Fun(P(n),\C)
\end{equation}
denote the full subcategory of functors satisfying the first five conditions in Definition \ref{parnerve}. The restriction map $\A_n \to \M_{\mathbb{\Lambda}_{\infty}}(\B_{\bullet})_n$ is a trivial Kan fibration, since a diagram in $\A_n$ is a left Kan extension of its restriction to $R_{\mathbb{\Lambda}_{\infty}}(n)$.

We shall show that the restriction map $\M_{\mathrm{full}}(\B_{\bullet})_n \to \A_n$ is a trivial Kan fibration, by showing that the diagrams in $\M_{\mathrm{full}}(\B_{\bullet})_n$ are precisely the right Kan extensions of their restriction to $P(n)$. As the differential is spherical, it suffices to show that, for a morphism $\varphi:\langle m \rangle \to \langle n \rangle$ ($m \ge 1$) such that $\varphi$ is injective on $\{0, \dots,m\}$ and any right Kan extension $A$, the mutation of the cube $A(\varphi_*(\widetilde{q}_m))$ is $(\C_{m},\C_{m-1})$-coCartesian.

For the following calculations, we introduce some notation: For a morphism $\phi: \lr{m} \to \lr{n}$ we denote by
$\widehat{\phi}: \lr{m+1} \to \lr{n}$ the morphism with $\widehat{\phi} \circ \partial_0 = \phi$ and $\widehat{\phi}(0) = \phi(m) - n -1$.
With this notation, the morphisms $A(-\infty,\phi) \to A(\widehat{\phi})$ are $(\C_{m+1}^{\perp},\C_{m+1})$-coCartesian
in our diagrams of interest.

We first compute the mutation of the morphism
\begin{equation}
\nonumber
A(-\infty,\psi \circ \partial_0) \to A(\psi)
\end{equation}
for a general morphism $\psi: \langle m \rangle \to \langle n \rangle$. It is given by
\begin{equation}
\nonumber
\fib[A(\widehat{\psi \circ \partial_0}) \to A(\psi)] \to A(\widehat{\psi \circ \partial_0}\circ \partial_m).
\end{equation}

In particular, with $\psi=\varphi \circ h(a_1, \dots,a_m)$, this describes the mutation of the cube $A(\varphi_*(\widetilde{q}_m))$.
The cube
\begin{equation}
\nonumber
\begin{tikzcd}
(\Delta^1)^{m+2} \arrow[r,"q_{m+1}"] & R(m+1) \arrow[r,"\widehat{\varphi} \circ -"] & R(n) \arrow[r,"A"] & \C
\end{tikzcd}
\end{equation}
is $(\C_{m+1},\C_m)$-coCartesian, so that its face in $\C_m$ induces a biCartesian cube in $\C_{m-1}$, by Lemma \ref{cartesian_cocartesian_mutation} since $d^2=0$.

The cube
\begin{equation}
\nonumber
\begin{tikzcd}
(\Delta^1)^{m+1} \arrow[r,"q_{m}"] & R(m) \arrow[r,"\widehat{\varphi \circ \partial_m} \circ -"] & R(n) \arrow[r,"A"] & \C
\end{tikzcd}
\end{equation}
is also $(\C_m,\C_{m-1})$-coCartesian by definition. These two statements now imply that the mutation of $A(\varphi_*(\widetilde{q}_m))$ is also $(\C_m,\C_{m-1})$-coCartesian.
\end{proof}
\begin{lemma}The restriction functor
\begin{equation}\nonumber
s \circ r:\M_{\mathrm{full}}(\B_{\bullet})_n \to \M_{\mathbb{\Xi}}(\B_{\bullet})_n
\end{equation}
is a trivial Kan fibration.
\end{lemma}
\begin{proof}
In the course of the proof, we shall introduce an ascending chain of intermediate full subcategories $R_{\mathbb{\Xi}}(n) \subset H_i(n) \subset R(n)$. Throughout, we let
\begin{equation}
\nonumber
\Se_i  \subset \Fun(H_i(n),\C)
\end{equation} 
denote the full subcategory of diagrams satisfying all the conditions from Definition \ref{parnerve} that make sense for it.

There are two preparatory extensions.
In the first step, we extend the diagrams by missing zero objects:
$H_{-2}(n) \subset R(n)$ is the subcategory spanned by $R_{\mathbb{\Xi}}(n)$ and the following objects:
\begin{itemize}
\item $\varphi: \langle m \rangle \to \langle n \rangle$ for $\varphi$ not injective on $\{0, \dots, m\}$,
\item $(-\infty,\varphi)$ for $\varphi:\langle m \rangle \to \langle n \rangle$ not injective on $\{-1, \dots,m-1\}$,
\item $-\infty_m$ for $m \in \mathbb{N}$.
\end{itemize}
The morphism $\Se_{-2} \to \M_{\mathbb{\Xi}}(\B_{\bullet})_n$ is a trivial Kan fibration because the objects of $\Se_{-2}$ are precisely the left Kan extensions of objects in $\M_{\mathbb{\Xi}}(\B_{\bullet})_n$.

In the second step, we extend the diagrams by all the objects obtainable by mutation: The diagram
$H_{-1}(n) \subset R(n)$ is the subcategory spanned by $H_{-2}(n)$ and objects $(-\infty,\varphi)$ for $\varphi:\langle m \rangle \to \langle n \rangle$ such that $\varphi(m) \ge n+1$. The morphism $\Se_{-1} \to \Se_{-2}$ is a trivial Kan fibration, because the objects in $\Se_{-1}$ are the right Kan extensions of the diagrams in $\Se_{-2}$:  Indeed, because right Kan extensions are composable, the added objects are given by filling in the limit vertices of the squares
\begin{equation}
\nonumber
\begin{tikzcd}
{A(- \infty,\varphi \circ \partial_0)} \arrow[d] \arrow[r] & A(-\infty_{m-1}) \arrow[d]      \\
A(\varphi) \arrow[r]                                       & A(\varphi \circ \partial_m)
\end{tikzcd}
\end{equation}
for $\varphi: \langle m \rangle \to \langle n \rangle$ such that $\varphi$ is injective on $\{0, \dots,m-1\}$, $\varphi(0)+n+1=\varphi(m)$ and $\varphi(0) \ge 0$.

For $m \in \NN$ we now let $H_m(n) \subset R(n)$ denote the full subcategory of $R(n)$ spanned by $H_{m-1}(n)$ and the following objects:
\begin{itemize}
        \item $\phi: \lr{m} \to \lr{n}$ such that $\phi(0)=-1$,
        \item $\phi: \lr{m+1} \to \lr{n}$ such that $\phi(0) = -1$ and $\phi(m+1)= n$,
        \item $(-\infty,\phi)$ for $\phi: \lr{m} \to \lr{n}$ such that $\phi(m) = n$.
\end{itemize}
We will show that the restriction $\Se_m \to \Se_{m-1}$
is a trivial Kan fibration for each $m$.
This will imply the claim of the Lemma as follows: The chain $\{H_m(n)\}_{m \in \NN}$
stabilizes at $H_n(n) \subset R(n)$, because there are no nondegenerate morphisms of higher dimension.
Note that this poset is equal to the poset $H_{-1}(n)$ after postcomposing with the paracyclic shift, so we may repeat the same
argument inductively to conclude that the restriction
$\M_{\mathrm{full}}(\B_{\bullet})_n \to \M_{\mathbb{\Xi}}(\B_{\bullet})_n$ is also a trivial Kan fibration.

It thus remains to show that $\Se_m \to \Se_{m-1}$ is a trivial Kan fibration for $m \ge 0$.
We show that the diagrams in $\Se_m$ are the ones arising from $\Se_{m-1}$ via repeated Kan extension, in the following steps:
\begin{enumerate}
        \item First extend to the objects $(-\infty,\phi)$ for $\phi:\lr{m} \to \lr{n}$ with $\phi(m-1)=\phi(m)=n$ via right Kan
                extension.

                This corresponds to filling in the limit vertex of the biCartesian square
\[\begin{tikzcd}
	{A(-\infty,\phi)} & {A(-\infty_m)} \\
	{A(\widehat{\phi})} & {A(\widehat{\phi} \circ \partial_{m+1})}
	\arrow[from=1-1, to=1-2]
	\arrow[from=1-1, to=2-1]
	\arrow[from=1-2, to=2-2]
	\arrow[from=2-1, to=2-2]
\end{tikzcd}\]
where $\widehat{\phi}: \lr{m+1} \to \lr{n}$ is again the morphism with $\widehat{\phi}(0)=-1$ and $\widehat{\phi} \circ \partial_0 =\phi$.
\item We then extend to all other objects $(-\infty,\phi)$ with $\phi: \lr{m} \to \lr{n}$ such that $\phi(m)=n$ via
        relative right Kan extension.

        Let $\widetilde{\phi}: \lr{m+1} \to \lr{n}$ denote the morphism with $\widetilde{\phi} \circ \partial_{m+1}=\phi$ and
        \[
                \widetilde{\phi}(m+1)=n+1.
        \]
        To compute the value of such an extension, we first note that by coinitiality
        it can be computed as the initial vertex of the $(\C_{m+1}^{\perp},\C_{m+1})$-Cartesian cube $Q$ whose top face is given by the top face of $A(\widetilde{\phi}_* \widetilde{q}_{m+1})$ and whose bottom face is
        obtained from the top face by ``replacing $-\infty$ with $0$'', so that edges along this coordinate are of the form
        \[\begin{tikzcd}
	{A(-\infty,\psi)} \\
        {A(\leftindex^{0}{\psi})}
	\arrow[from=1-1, to=2-1]
\end{tikzcd}\]
where $\leftindex^{0}{\psi}: \lr{m+1} \to \lr{n}$ denotes
the morphism with $\leftindex^{0}{\psi}(0)=0$ and $\leftindex^{0}{\psi} \circ \partial_0 = \psi$.
For the extension of a diagram in $\Se_{m-1}$ the cube thus described is $(\C_{m+1}^{\perp},\C_{m+1})$-Cartesian if and only if
the cube $A(\widetilde{\phi}_* \widetilde{q}_{m+1})$ is $(\C_{m+1}^{\perp},\C_{m+1})$-Cartesian
(which is one of the conditions imposed on diagrams in $\Se_m$). Indeed, let
$\leftindex^{0}{\widetilde{\phi}}: \lr{m+2} \to \lr{n}$
denote the morphism with $\leftindex^{0}{\widetilde{\phi}}(0)=0$ and $\leftindex^{0}{\widetilde{\phi}} \circ \partial_0 = \widetilde{\phi}$.
The cube $A(\widetilde{\phi}_* \widetilde{q}_{m+1})$ is then the composite of the cube $Q$ and the face of
$A(\leftindex^0{\widetilde{\phi}}_* q_{m+2})$ lying in $\C_{m+1}$. The cube $A(\leftindex^0{\widetilde{\phi}}_* q_{m+2})$
is $(\C_{m+2},\C_{m+1})$-coCartesian, so its face in $\C_{m+1}$ becomes biCartesian in $\C_{m+1}^{\perp}$ because $d^2 \simeq 0$.
\item
        Next we extend to all $\phi: \lr{m+1} \to \lr{n}$ with $\phi(0)=-1$ and $\phi(m+1)=n$ by a relative left Kan extension.

        By a simple cofinality argument this corresponds to filling in, for each $\phi$
        the $((\C_{m+1})^{\perp},\C_{m+1})$-coCartesian edge
        \[
                A(-\infty,\phi \circ \partial_0) \to A(\phi).
        \]
\item
        Finally, we extend to the missing objects $\phi: \lr{m} \to \lr{n}$ with $\phi(0)=-1$ by a left Kan extension.

        This corresponds to filling in the colimit vertex of biCartesian squares
        \[\begin{tikzcd}
	{A(-\infty,\widetilde{\phi} \circ \partial_0)} & {A(-\infty_m)} \\
	{A(\widetilde{\phi})} & {A(\phi)}
	\arrow[from=1-1, to=1-2]
	\arrow[from=1-1, to=2-1]
	\arrow[from=1-2, to=2-2]
	\arrow[from=2-1, to=2-2]
\end{tikzcd}\]
where $\widetilde{\phi} :\lr{m+1} \to \lr{n}$ is the morphism with $\widetilde{\phi}(m+1)=n$ and $\widetilde{\phi} \circ \partial_{m+1}=\phi$.
Indeed, the punctured square is cofinal in the comma category after left Kan extension to the (vanishing) mutation squares
for the degenerate morphisms lying over $\phi$.
\end{enumerate}
It follows from the description of the above steps and the properties of spherical functors, in particular the mutation computation
of Lemma \ref{lem:mutation_computation}, that the iterated Kan extensions
are precisely the functors in $\Se_m$, which concludes the argument.

For better comprehension, we illustrate how this extension proceeds, starting from the step $H_{-1}(n) \subset H_0(n)$:
The first step of the above procedure is not applicable for $m=0$, so the first step is to extend to the value $A(-\infty,n)$ by
filling in the initial vertex in the diagram
\[\begin{tikzcd}
	{A(-\infty,n)} & {A(-\infty,n+1)} \\
	{A(0,n)} & {A(0,n+1)} \\
	{A(n,n)} & {A(n,n+1),}
	\arrow[from=1-1, to=1-2]
	\arrow[from=1-1, to=2-1]
	\arrow[from=1-2, to=2-2]
	\arrow[from=2-1, to=2-2]
	\arrow[from=2-1, to=3-1]
	\arrow[from=2-2, to=3-2]
	\arrow[from=3-1, to=3-2]
\end{tikzcd}\]
making the inner and outer square a $(\C_1^{\perp},\C_1)$-Cartesian square.

Then we fill in the value $A(-1,n)$ via the $(\C_1^{\perp},\C_1)$-coCartesian edge $A(-\infty,n) \to A(-1,n)$ and
utilize the biCartesian square
\[\begin{tikzcd}
	{A(-\infty,n)} & {A(-\infty_0)} \\
	{A(-1,n)} & {A(-1)}
	\arrow[from=1-1, to=1-2]
	\arrow["{!}", from=1-1, to=2-1]
	\arrow[from=1-2, to=2-2]
	\arrow[from=2-1, to=2-2]
\end{tikzcd}\]
to fill in the vertex $A(-1)$.
This describes the complete extension to $H_0(n)$.
In the first step of the extension $H_0(n) \subset H_1(n)$ we add $(-\infty,n,n)$, which corresponds to filling in the limit of the
biCartesian square
\[
\begin{tikzcd}
A(-\infty,n,n) \arrow[r] \arrow[d] & A(-\infty_1) \arrow[d] \\
A(-1,n,n) \arrow[r] & A(-1,n)
\end{tikzcd}
\]
We then fill in the values at $(-\infty,i,n)$ for $0 \le i \le n-1$ via a diagram of cubes
\[\begin{tikzcd}[sep=tiny]
	& {A(-\infty,i,n+1)} && {A(-\infty,n,n+1)} \\
	{A(-\infty,i,n)} && {A(-\infty,n,n)} \\
	& {A(0,i,n+1)} && {A(0,n,n+1)} \\
	{A(0,i,n)} && {A(0,n,n)} \\
	& {A(i,i,n+1)} && {A(i,n,n+1)} \\
	{A(i,i,n)} && {A(i,n,n)}
	\arrow[from=1-2, to=1-4]
	\arrow[from=1-2, to=3-2]
	\arrow[from=1-4, to=3-4]
	\arrow[from=2-1, to=1-2]
	\arrow[from=2-1, to=2-3]
	\arrow[from=2-1, to=4-1]
	\arrow[from=2-3, to=1-4]
	\arrow[from=2-3, to=4-3]
	\arrow[from=3-2, to=3-4]
	\arrow[from=3-2, to=5-2]
	\arrow[from=3-4, to=5-4]
	\arrow[from=4-1, to=3-2]
	\arrow[from=4-1, to=4-3]
	\arrow[from=4-1, to=6-1]
	\arrow[from=4-3, to=3-4]
	\arrow[from=4-3, to=6-3]
	\arrow[from=5-2, to=5-4]
	\arrow[from=6-1, to=5-2]
	\arrow[from=6-1, to=6-3]
	\arrow[from=6-3, to=5-4]
\end{tikzcd}\]
where both the upper and the outer cube are $(\C_2^{\perp},\C_2)$-Cartesian. Finally, we utilize the biCartesian squares
\[\begin{tikzcd}
	{A(-\infty,i,n)} & {A(-\infty_1)} \\
	{A(-1,i,n)} & {A(-1,i)}
	\arrow[from=1-1, to=1-2]
	\arrow["{!}", from=1-1, to=2-1]
	\arrow[from=1-2, to=2-2]
	\arrow[from=2-1, to=2-2]
\end{tikzcd}\]
to fill in first $A(-1,i,n)$ via the $(\C_2^{\perp},\C_2)$-coCartesian edge and then $A(-1,i)$.
\end{proof}
\begin{corollary}\label{Mequiv}
The restriction functor $\M_{\mathbb{\Lambda}_{\infty}}(\B_{\bullet})_n \to \M_{\mathbb{\Xi}}(\B_{\bullet})_n$ is a categorical equivalence.
\end{corollary}
\begin{proof}
Immediate from the above lemmas.
\end{proof}
Having shown that $s:\M_{\mathbb{\Lambda}_{\infty}}(\B_{\bullet})_n \to \M_{\mathbb{\Xi}}(\B_{\bullet})_n$ is an equivalence, we now introduce interpolating constructions to transport this result to the restriction map $\N_{\mathbb{\Lambda}_{\infty}}(\B_{\bullet})_n \to \N_{\mathbb{\Xi}}(\B_{\bullet})_n$:

For $n \in \mathbb{N}$ let $I(n) \subset \NN^{\op} \times\NN^{\op}_{\lr{n}/} \times  \NN^{\op}$ denote the full subcategory spanned
by objects of the form $(k,\phi: \lr{m} \to \lr{n},l)$ with $l \le m$.
There is a projection functor $I(n) \to \mathbb{N}^{\mathrm{op}}$ given by $(k,\phi:\lr{m} \to \lr{n},l) \mapsto \max(m,k)$.
There are inclusions
\[
        j_0:\mathbb{N}^{\mathrm{op}} \times \mathbb{N}^{\mathrm{op}}_{/ \langle n \rangle} \to I(n),
        \, (k,\phi:\lr{m} \to \lr{n}) \mapsto (k,\phi,m)
\]
and
\[
        j_1:\mathbb{N}^{\mathrm{op}}_{/ \langle n \rangle} \to I(n),  \, j_1(\phi)=(0,\phi,0),
\]
which yield pullbacks
\begin{equation}
\nonumber
\begin{split}
j_0^*:\Fun_{\mathbb{N}^{\mathrm{op}}}(I(n),\chi(\B_{\bullet})) &\to \Fun_{\mathbb{N}^{\mathrm{op}}}(\mathbb{N}^{\mathrm{op}} \times \mathbb{N}^{\mathrm{op}}_{/ \langle n \rangle},\chi(\B_{\bullet})) \\
&\cong \Fun(\mathbb{N}^{\mathrm{op}}_{/ \langle n \rangle},\Fun_{\mathbb{N}^{\mathrm{op}}}(\mathbb{N}^{\mathrm{op}},\chi(\B_{\bullet}))). \\
j_1^*:\Fun_{\mathbb{N}^{\mathrm{op}}}(I(n),\chi(\B_{\bullet})) &\to \Fun_{\mathbb{N}^{\mathrm{op}}}(\mathbb{N}^{\mathrm{op}}_{/ \langle n \rangle},\chi(\B_{\bullet}))
\end{split}
\end{equation}
\begin{definition}\label{def:mediatingnerve}
Let 
\begin{equation}\nonumber
        \on{A}_{\mathbb{\Lambda}_{\infty}}(\B_{\bullet})_n \subset \Fun_{\mathbb{N}^{\mathrm{op}}}(I(n),\chi(\B_{\bullet}))
\end{equation}
denote the full subcategory spanned by diagrams $X:I(n) \to \chi(\B_{\bullet})$ such that:
\begin{enumerate}
\item $j_0^*(X) \in \M_{\mathbb{\Lambda}_{\infty}}(\B_{\bullet})_n$ under the above identification,
\item $j_1^*(X) \in \N_{\mathbb{\Lambda}_{\infty}}(\B_{\bullet})_n$,
\item $X(k,\varphi: \lr{m} \to \lr{n},l) \in \B_{\max(m,k)}$ is a zero object if $k \neq l$, \label{item:zeros}
\item For $\varphi : \langle m \rangle \to \langle n \rangle$ and $0 < i \le m$ the square
\[
\begin{tikzcd}
{X(i,\varphi,i)} \arrow[r] \arrow[d] & {X(i-1,\varphi,i)} \arrow[d] \\
{X(i,\varphi,i-1)} \arrow[r]       & {X(i-1,\varphi,i-1)}            
\end{tikzcd}
\]
is biCartesian in $\B_m$.
\label{item:squares}
\end{enumerate}
\end{definition}
\begin{lemma}The maps
        \[
                j_0^*:\on{A}_{\partwo}(\B_{\bullet})_n \to \M_{\mathbb{\Lambda}_{\infty}}(\B_{\bullet})_n
        \]
        and
        \[
                j_1^*:\on{A}_{\partwo}(\B_{\bullet})_n \to \N_{\mathbb{\Lambda}_{\infty}}(\B_{\bullet})_n
        \]
        are equivalences.
\end{lemma}
\begin{proof}
We only show this for $j_0^*$, the other argument is analogous.
Let $J(n) \subset I(n)$ denote the full subcategory spanned by the image of $j_0$ and the objects $(k,\phi,l)$ with $k \neq l$.
We claim that the diagrams in $\on{A}_{\partwo}(\B_{\bullet})_n$ are precisely those obtained from diagrams in
$\M_{\partwo}(\B_{\bullet})_n$ by first a $\pi$-right Kan extension along $\im j_0 \subset J(n) \subset I(n)$ and
then a $\pi$-left Kan extension along $J(n) \subset I(n)$.
It is easy to see that such an iterated Kan extension $X$ satisfies the conditions \ref{item:zeros} and \ref{item:squares} of Definition \ref{def:mediatingnerve}. It thus
remains to note that $j_1^*(X) \in \N_{\partwo}(\B_{\bullet})_n$, which follows immediately from the fact that
a square
\[\begin{tikzcd}
	b & 0 \\
	0 & a
	\arrow[from=1-1, to=1-2]
	\arrow[from=1-1, to=2-1]
	\arrow[from=1-2, to=2-2]
	\arrow[from=2-1, to=2-2]
\end{tikzcd}\]
in $\chi(\B_{\bullet})$ with $a \in \B_{m-1}$ and all other objects in $\B_m$ induces a $(\C_{m},\C_{m-1})$-(co)Cartesian
square if and only if the induced morphism $b[1] \to a$ is $\pi$-(co)Cartesian.

(The functor $j_0^*$ also involves forgetting some extraneous zero object data:
For $X \in \on{A}_{\partwo}(\B)_n$ and $m > k$ we have
$X(k,\phi: \lr{m} \to \lr{n},m) \in \B_m$ (not $\in \B_k$).
A simple Kan extension argument shows that this forgetting is an equivalence.)
\end{proof}
\begin{corollary}The restriction map $\N_{\partwo}(\B_{\bullet})_n \to \N_{\mathbb{\Xi}}(\B_{\bullet})_n$ is a weak equivalence.
\end{corollary}
\begin{proof}
From the above construction, and by repeating the construction and lemmas with only the morphisms in $\Xi$, we obtain a commutative diagram
\begin{equation}
\nonumber
\begin{tikzcd}
        \M_{\mathbb{\Lambda}_{\infty}}(\B_{\bullet})_n \arrow[d] & \on{A}_{\partwo}(\B_{\bullet})_n \arrow[l] \arrow[r] \arrow[d] & \N_{\mathbb{\Lambda}_{\infty}}(\B_{\bullet})_n \arrow[d] \\
        \M_{\mathbb{\Xi}}(\B_{\bullet})_n            & \on{A}_{\mathbb{\Xi}}(\B_{\bullet})_n \arrow[l] \arrow[r]           & \N_{\mathbb{\Xi}}(\B_{\bullet})_n           
\end{tikzcd}
\end{equation}
where all the horizontal arrows are equivalences. Further, the left vertical arrow is an equivalence by Corollary \ref{Mequiv}. This implies that all arrows in the diagram are equivalences, yielding the desired result.
\end{proof}
\section{The paracyclic equivalence and the circle action}
\label{sec:paratwo_equiv}
There are again classes of weak equivalences $\loc$ in $\Ch_{\ge 0}^{\mathrm{S}}(\St)$ and $\St_{\mathbb{\Lambda}_{\infty}}$ given by the levelwise equivalences.
\begin{theorem}\label{thm:para_equiv}
The normalized spherical complex functor and the categorified paracyclic nerve functor induce inverse equivalences
\begin{equation}
\nonumber
\on{C}:\loc \St_{\mathbb{\Lambda}_{\infty}}\leftrightarrow \loc \Ch_{\ge 0}^{\mathrm{S}}(\St) :\N_{\mathbb{\Lambda}_{\infty}}
\end{equation}
between the $\infty$-categorical localizations at the classes of weak equivalences.
\end{theorem}
\begin{proof}
        This reduces to the simplicial Dold-Kan equivalence via mutatis mutandis the same argument as given in \cite[\S
        6]{heine:dk}. Explicitly, there are zigzags
        \[
\begin{tikzcd}
        \id \arrow[r] & \Gamma \circ \chi & \on{C} \circ \N_{\mathbb{\Delta}} \arrow[l] & \on{C} \circ \N_{\mathbb{\Lambda}_{\infty}} \arrow[l]
\end{tikzcd}
\]
of natural weak equivalences of chain complexes and by \cite[Tag 023M]{kerodon} all the transformations are adjoint-preserving in
the sense that their Grothendieck construction preserves Cartesian edges. The chain complexes occurring in the above are therefore
automatically all spherical.

There is also a zigzag of natural transformations
\[
\begin{tikzcd}
        \id \arrow[r, "\eta"] & \mathbb{\Gamma} \circ \bbchi & \mathcal{F}_{\partwo} \arrow[l, "\alpha_{\partwo}"'] \arrow[r,
        "\beta_{\partwo}"] & \widetilde{\N}_{\partwo} \circ \on{C} & \N_{\partwo} \circ \on{C} \arrow[l, "\theta_{\partwo}"']
\end{tikzcd}
\]
of $2$-paracyclic stable $\infty$-categories which are weak equivalences by comparison with the $2$-simplicial zigzag.
\end{proof}
We deduce the following consequence which may be seen as a generalization of the $S^1$-action on stable $\infty$-categories introduced in \cite{lurie:rotation}.
\begin{cor}
        There is a canonical $S^1$-action on the $\infty$-category $\loc \Ch_{\ge 0}^{\mathrm{S}}(\St)$
        of connective spherical chain complexes.
\end{cor}
\begin{proof}
        The cyclic shifts
        \[
                t_n^{n+1}:\lr{n} \to \lr{n}, i \mapsto i+n+1
        \]
        yield a natural automorphism of the identity functor
        on $\partwo$ and therefore a $\Bop \ZZ$-action on $\partwo$. This in turn yields an $S^1$-action on the category
$\St_{\mathbb{\Lambda}_{\infty}}$ which descends to the localization at levelwise equivalences.
By Theorem \ref{thm:para_equiv} this in turn induces an $S^1$-action on $\loc \Ch_{\ge 0}^{\mathrm{S}}(\St)$.
\end{proof}
\begin{cor}
For any subgroup  $H \subset \ZZ$ there is an equivalence of homotopy fixed points
\[
        (\loc \Ch_{\ge 0}^{\mathrm{S}}(\St))^H \simeq (\loc \St_{\mathbb{\Lambda}_{\infty}})^H.
\]
\end{cor}
For $H =\ZZ$ the above yields a cyclic version of the Dwyer-Kan correspondence. More generally it yields an
$n$-cyclic version of the Dwyer-Kan correspondence for any $n \ge 1$.
We hope to give more concrete descriptions of the equivalences in future work.

The formula for the $S^1$-action on connective spherical complexes resembles that of the classical situation, with an additional
shift that is not visible in the decategorified setting.
\begin{prop}
        For $\A_{\bullet} \in \St_{\partwo}$ and $n \in \NN$ let $\epsilon^{\mathrm{R}}_{n}$ denote the counit of the adjunction
        \[
                d_{n+1}:\bar{\A}_{n+1} \leftrightarrow \bar{\A}_{n}: \delta
        \]
        and let $\eta^{\mathrm{R}}_{n}$ denote the unit of the adjunction
        \[
                d_{n}:\bar{\A}_{n} \leftrightarrow \bar{\A}_{n-1}: \delta
        \]
        There is an equivalence
        \begin{equation}
                T_{n}^{n+1} \simeq \cof(\epsilon^{\mathrm{R}}_{n})^{n+1} \circ \fib(\eta^{\mathrm{R}}_n)^n \circ \Sigma^{(n+1)n}
        \end{equation}
        of functors on $\bar{\A}_n$.
\end{prop}
\begin{proof}
        For brevity, we write $\epsilon=\epsilon^{\mathrm{R}}_n$ and $\eta=\eta^{\mathrm{R}}_n$. Recall the formulas for these functors from Lemma \ref{lem:etalepsr} and Lemma \ref{lem:etarepsl}.
        We first show that $\cof^{n+1}(\epsilon)$ may be computed as the limit of the restriction of the $2$-paracyclic object to
        the full subcategory $P \subset \partwo^{(\op,-)}(\lr{n},\lr{n})$ spanned by
        \[
                T_n^i \circ d_{n+1} \circ f_{n+1}(a_0,\dots,a_n)^* \circ s_{n+1}
        \]
        with $0 \le i \le n$ and $(a_0,\dots,a_n) \notin \{(0,\dots,0),(1,\dots,1)\}$ and the object $T^{n+1}$. This diagram
        category can be identified with the join of $n$ doubly-punctured $(n+1)$-dimensional cubes with a cube missing only its
        initial vertex. The limit along $P$ may therefore be computed by successive Kan extensions filling in the limits of the
        cubes.
        Inductively, these limits are given by
        \[
                T_n^i \circ \cof(\epsilon)^{n+1-i},
        \]
        because for $(a_0,\dots,a_n) \notin \{(0,\dots,0),(1,\dots,1)\}$ the natural map
        \[
                d_{n+1} \circ f_{n+1}(a_0,\dots,a_n)^* \circ s_{n+1} \to d_{n+1} \circ f_{n+1}(a_0,\dots,a_n)^* \circ
                s_{n+1} \circ \cof(\epsilon) 
        \]
        is an equivalence: Indeed, the morphism $\sigma_{n+1} \circ f_{n+1}(a_0,\dots,a_n) \circ \partial_{n+1}$ is not
        surjective onto $\ZZ$, so the induced morphisms along one coordinate in the limit cube defining $\epsilon$ are equivalences.

        We also make an observation regarding $\eta$: Let
        \[
                r_n= f_n(1,\dots,1)^* \circ s_n \circ d_n
        \]
        denote the final vertex of the cube whose total fiber computes $\eta$. For a morphism $\phi:\lr{n} \to \lr{n}$ such that
        $n \notin \im \phi \subset \ZZ$, there is a natural equivalence
\[
        \phi^* \circ \fib(\eta) \simeq \phi^* \circ r_n [-(n+1)].
\]
This follows, because for $a_{n-1}=0$ the morphism
\[
        \phi^* \circ f_n(a_0,\dots,a_{n-2},0)^* \to \phi^* \circ f_n(a_0,\dots,a_{n-2},0)^* \circ s_n \circ d_n
\]
is an equivalence and if $a_{n-1}=1$ we have
\[
        f_n(a_0,\dots,a_{n-2},1)^* \simeq 0 \simeq f_n(a_0,\dots,a_{n-2},1)^* \circ s_n \circ d_n
\]
on $\bar{A}_n$ unless $(a_0,\dots,a_{n-1})=(1,\dots,1)$.

Using this fact and the formula for $\cof(\epsilon)^{n+1}$, we compute $\cof(\epsilon)^{n+1} \circ \fib(\eta)^n$ as the limit over
$P$ of the diagram
\[
        T_n^i \circ d_{n+1} \circ f_{n+1}(a_0,\dots,a_n)^* \circ s_{n+1} \circ \fib(\eta)^n
\]
with final vertex $T_n^{n+1} \circ \fib(\eta)^n$.
The intermediate limits of cubes are given by
\[
        T_n^{n+1} \circ \tfib(f_n(a_0,\dots,a_{n-2-i},0,\dots,0)^* \to f_n(a_0,\dots,a_{n-2-i},0,\dots,0)^* \circ s_n \circ d_n) \circ
        \fib(\eta)^i [-n \cdot (n-i)]
\]
and the final Kan extension then yields $\cof(\epsilon)^{n+1} \circ \fib(\eta)^n \simeq T_n^{n+1} [-n \cdot (n+1)]$.
\end{proof}
\begin{exa}
        For a stable $\infty$-category $\A$ considered as a spherical complex concentrated in degree $1$ the composites of
        adjoints vanish, so $\cof(\epsilon_1^{\mathrm{R}}) \simeq \id \simeq \fib(\eta_n^{\mathrm{R}})$ and the cyclic shift is given by the twofold suspension
        \[
                \Sigma^2:\A \to \A
        \]
        thus recovering Lurie's $S^1$-action on the $\infty$-category of stable $\infty$-categories.
\end{exa}

\printbibliography

\end{document}